\documentclass[11pt,a4paper]{article}
\usepackage[T1]{fontenc}
\usepackage{lmodern,microtype}
\usepackage[margin=27mm]{geometry}
\usepackage{amsmath,amssymb,amsthm,mathtools}
\usepackage{booktabs,longtable,array}
\usepackage{graphicx}
\usepackage{xcolor}
\usepackage[colorlinks=true,linkcolor=blue!45!black,citecolor=blue!45!black,urlcolor=blue!55!black]{hyperref}
\newtheorem{theorem}{Theorem}[section]
\newtheorem{lemma}[theorem]{Lemma}
\newtheorem{conjecture}[theorem]{Conjecture}
\newtheorem{proposition}[theorem]{Proposition}
\newtheorem{corollary}[theorem]{Corollary}
\theoremstyle{definition}
\theoremstyle{remark}\newtheorem{remark}[theorem]{Remark}
\numberwithin{equation}{section}
\allowdisplaybreaks[2]
\title{Kleene-M\o ller's conjecture on compact embedded rotational self-shrinker}
\author{Oscar Perdomo\thanks{Department of Mathematics, Central Connecticut State University, New Britain, CT 06050. \texttt{perdomoosm@ccsu.edu}.}
\and Guoxin Wei\thanks{School of Mathematical Sciences, South China Normal University, Guangzhou 510631, China. \texttt{weiguoxin@tsinghua.org.cn}.}}
\date{}
\begin{document}
\maketitle
\begin{abstract}
In \cite{KM},  Kleene and M\o ller conjectured that an $n$-dimensional compact embedded rotational self-shrinker
 diffeomorphic to $S^1\times S^{n-1}$ in $\mathbb R^{n+1}$ for every $n\ge2$ is Angenent's torus. In this paper, we confirm this conjecture. We first prove that the profile curve of every such hypersurface is invariant under reflection in the line through the origin perpendicular to the rotation axis, then we show that there is only one such rotational self-shrinking hypersurface with a profile curve invariant under this reflection.
\end{abstract}
\noindent\textbf{Keywords.} Mean curvature flow, self-shrinkers,
Angenent's torus, embedded.

\begin{center}
  \includegraphics[width=\linewidth,height=.35\textheight,keepaspectratio]{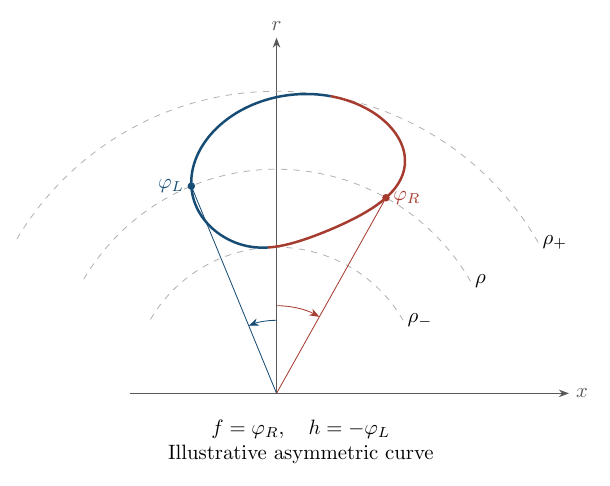}
\end{center}

\section{Introduction}

\indent \ \ \ \ 
This paper is concerned with study on the possible singularities of the mean curvature  flow, which is
one of  the most important problems in
the research  on the mean curvature flow. By making use of Huisken's monotonicity formula,  we  know that
a solution to the flow is asymptotically self-similar near a given type I singularity. Thus, it
is modeled  by  self-shrinking solutions of the flow.

An  $n$-dimensional  hypersurface   $X: M\rightarrow \mathbb{R}^{n+1}$  in the $(n+1)$-dimensional
Euclidean space $\mathbb{R}^{n+1}$  is called {\it a self-shrinker} if it satisfies
\begin{equation*}
 H+ \dfrac{1}{2}\langle X, N\rangle=0,
\end{equation*}
where  $N$  and $ H$ denote the unit normal vector  and mean curvature of  this
hypersurface.
Since self-shrinkers  describe all possible  blow-ups at a given singularity, self-shrinkers play an important role
in the study on singularities  of the mean curvature flow.  \newline
 
 Angenent \cite{Angenent} constructed a compact embedded rotational self-shrinker of
topology $S^1\times S^{n-1}$. Drugan and Nguyen \cite{DN} gave a variational construction of
an embedded rotational self-shrinking torus. Rotational symmetry reduces the self-shrinker equation to an
ordinary differential equation for a profile curve in a meridian
half-plane.  A rotational hypersurface is invariant under the full group of rotations
fixing an affine line pointwise. In this paper, a rotational torus in
dimension $n$ is a hypersurface diffeomorphic to $S^1\times S^{n-1}$.

Drugan and Kleene \cite{DK} constructed infinitely many immersed rotational self-shrinkers, including examples of torus topology.
Kleene and M\o ller \cite{KM} classified complete embedded rotational
self-shrinkers into the plane, cylinder, sphere, and torus topological
types $S^1\times S^{n-1}$. In the same paper,  Kleene and M\o ller \cite{KM} proposed the following conjecture (see also the survey by Drugan, Lee, and Nguyen \cite{DLN}, \cite{P1}).

\begin{conjecture}
An $n$-dimensional compact embedded rotational self-shrinker
diffeomorphic to $S^1\times S^{n-1}$ in $\mathbb R^{n+1}$ for every $n\ge2$ is Angenent's torus.
\end{conjecture}

In this paper, we confirm this conjecture. In fact, we prove

\begin{theorem}\label{main:theorem}
 An $n$-dimensional compact embedded rotational
self-shrinker diffeomorphic to $S^1\times S^{n-1}$ in $\mathbb R^{n+1}$ ($n\ge2$) is just Angenent's torus.
\end{theorem}

Combinig the result of Kleene and M\o ller \cite{KM}, one has the following

\begin{corollary}
If $\Sigma\subset\mathbb R^{n+1}$ is a complete embedded rotational self-shrinker, then $\Sigma$ is one of the following:  $n$-dimensional hyperplane in $\mathbb R^{n+1}$, round cylinder $\mathbb R \times S^{n-1}(\sqrt{2(n-1)})$, round sphere $S^{n}(\sqrt{2n})$, Angenent's torus.
\end{corollary}

Several subsequent works address compactness and finiteness in the
rotationally symmetric class. Mramor proved compactness results and,
for each $n\ge3$, finiteness up to rigid motions among closed embedded
rotational self-shrinkers whose profile curves are convex and invariant
under reflection in the line through the origin perpendicular to the
rotation axis \cite[Theorem~1.3(3)]{Mramor}.
Ma, Muhammad, and M\o ller obtained entropy bounds and smooth compactness,
and proved that, for every $n\ge2$, there are only finitely many complete
embedded rotational self-shrinkers, up to rigid motions, with reflection
symmetry in the hyperplane perpendicular to the rotation axis
\cite[Theorem~1.3]{MMM}. Their finiteness theorem does not require
convexity of the profile curve. Theorem~\ref{main:theorem} proves uniqueness
in the compact torus case without assuming either reflection symmetry
or convexity of the profile curve.

Some of the comparison techniques used by Peng \cite{Peng} in his study of
rotational self-shrinkers were very useful in this research.

There are two distinct issues in proving uniqueness. We first show that
an arbitrary embedded closed profile curve is symmetric with respect to the line
through the origin perpendicular to the rotation axis. We then prove
uniqueness among profile curves with this symmetry.

In Section~\ref{sec:reflection} we show that every simple closed solution must be symmetric. We first prove that a compact embedded rotational self-shrinking torus has no umbilical points (Lemma~\ref{re:gap}). In other words, the principal curvature along the profile curve never agrees with the principal curvature along the spheres obtained by rotation. Alencar, Silva Neto, and Zhou \cite[Section~4]{ASNZ} previously studied this curvature difference for rotational self-shrinking surfaces in $\mathbb R^3$, using a function whose zeros correspond to umbilical points.

We then use the nonvanishing of the curvature difference to show that the closed curve $(x(s),\rho(s)^2)$ is strictly convex, where $\rho=\sqrt{x^2+r^2}$. It follows that $\rho$ has exactly one minimum $\rho_-=\min\rho$ and one maximum $\rho_+=\max\rho$, and we show that $\rho_-<\sqrt{2n}<\rho_+$ (Lemma~\ref{re:radial}). This allows us to describe the profile curve as two graphs in polar coordinates and to define the functions $f$ and $h$ shown in the figure between the abstract and the introduction. The section ends by showing that the functions $f$ and $h$ must agree, and therefore the simple closed solution must be symmetric.

in section \ref{sy:geometry} we consider symmetric profile embedded curve and in particular we show that they must by strictly convex. We also show that the maximum distance to the $r$-axis must be smaller than $\sqrt{2}$. Proposition \ref{sy:width-convexity}. 

\begin{figure}[htbp]
  \centering
  \includegraphics[width=\linewidth,height=.35\textheight,keepaspectratio]{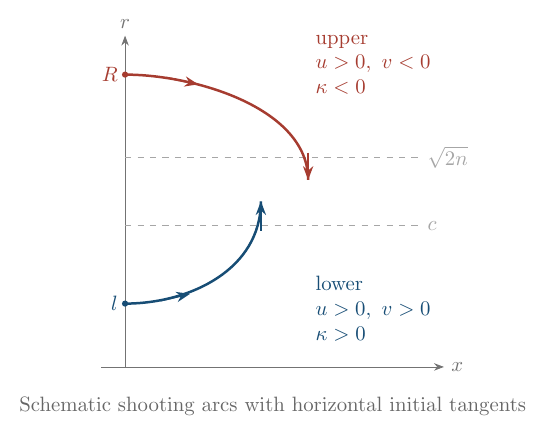}
  \caption{Here $u=\dot{x}=\cos\alpha$, $v=\dot{r}=\sin\alpha$.}\label{twoshoots}
\end{figure}

In Section~\ref{sy:shooting} we compare two families of solutions of the profile curve equation,
starting orthogonally from the $r$ axis (see Figure~\ref{twoshoots}). We follow each curve until its
tangent becomes parallel to the reflection line and study how the
position of this point changes as the initial point varies. Section~\ref{sy:shooting}
shows the desired monotonicity under the additional assumption that a function $G$ is positive.
In the following sections we show that $G>0$ along the relevant solutions and use this
monotonicity to exclude two different symmetric closed profile curves.

The treadmill-sled coordinates \cite{PerdomoCMC,PerdomoMinimal}
helped simplify and organize the arclength calculations underlying the
argument. These coordinates are the negatives of the tangential and normal
components of the position vector along the profile curve.

\paragraph{ AI Usage Statement.}  AI tools assisted with mathematical exploration, computations, proof
development, and manuscript revision. The authors have verified the proofs and take full responsibility for
the content and conclusions of this paper.

\paragraph{Acknowledgment.}
The first author is very grateful to the second author and his research
group for their warm hospitality during his visit to South China Normal
University in May 2026.

\section{Reflection of every embedded closed profile curve }\label{sec:reflection}

In this section, we prove that an embedded rotational self-shrinker
with topology $S^1\times S^{n-1}$ is invariant under reflection across
a plane perpendicular to its axis of rotation.

Let $n\ge2$ and put $m=n-1$.
By Drugan \cite[Claim~14, pp.~81--82]{DruganThesis2014}, the rotation
axis of a compact embedded rotational self-shrinker passes through the
origin. After an orthogonal transformation, we take this axis to be
the $x$-axis. For a hypersurface as in Theorem~\ref{main:theorem},
\cite[Theorem~2 and Remark~1]{KM} gives a smooth simple closed profile curve
$\gamma$ in the half-plane $\{(x,r):r>0\}$. We denote the hypersurface
obtained by rotating $\gamma$ about the $x$-axis by
\[
 \Sigma_\gamma
 =\{(x,r\theta):(x,r)\in\gamma,\ \theta\in S^{n-1}\}.
\]
We orient $\gamma$ counterclockwise and write $X(s)=(x(s),r(s))$ using
Euclidean arclength $s$. Let $\alpha$ be the angle of its tangent with
the positive $x$-axis and let $\kappa=\alpha_s$ be its signed curvature.
As in \cite[Section~2.2, equation~(2.3), p.~9]{DruganThesis2014} and
\cite[equation~(6)]{Angenent}, the profile curve  satisfies
\begin{equation}\label{re:phase}
 x_s=u=\cos\alpha,\qquad r_s=v=\sin\alpha,\qquad
 \kappa=\alpha_s=\frac{xv}{2}-\left(\frac r2-\frac mr\right)u.
\end{equation}
At $(x,r\theta)\in\Sigma_\gamma$, choose the unit normal
$N_{\Sigma_\gamma}=(-v,u\theta)$ and the shape operator
$\mathcal S=-dN_{\Sigma_\gamma}$. The principal curvatures of
$\Sigma_\gamma$ are
\begin{equation}\label{re:principal-curvatures}
 \kappa=\alpha_s\quad\text{in the profile curve  direction},\qquad
 \kappa_o=-\frac ur\quad\text{in the spherical directions}.
\end{equation}
The spherical value is repeated $m=n-1$ times.
Writing $N=(-v,u)$ for the profile curve  normal, the scalar mean curvature is
\[
 H=\operatorname{tr}\mathcal S
 =\kappa+m\kappa_o
 =\kappa-\frac{mu}{r}
 =-\frac12\langle X,N\rangle
 =\frac{xv-ru}{2}.
\]
Set
\begin{gather*}
 \rho=|X|,\qquad D=xu+rv,\qquad
 Y=r(\kappa-\kappa_o)=r\kappa+u=rH+nu,\\
 W=r^m e^{-\rho^2/4},\qquad \omega=\frac{W_s}{W}.
\end{gather*}
The profile curve  equation is the geodesic equation for the metric
$W^2(dx^2+dr^2)$. The round cylinder and sphere in
\cite[Theorem~2]{KM} correspond, respectively, to the profile curves
\begin{equation}\label{re:cylinder-profile curve }
 \gamma_c(s)=(s,\sqrt{2m}),\qquad s\in\mathbb R,
\end{equation}
and
\begin{equation}\label{re:sphere-profile curve }
 \gamma_{\mathrm{sph}}(s)
 =\sqrt{2n}\left(\sin\frac{s}{\sqrt{2n}},\cos\frac{s}{\sqrt{2n}}\right),
 \qquad |s|<\frac{\pi\sqrt{2n}}2.
\end{equation}
We can check that both solve \eqref{re:phase}, so their images are
geodesics for this metric.

Kleene and M\o ller \cite[Proposition~2(2)]{KM} prove that a complete
closed solution with two vertical tangents in the first quadrant cannot
be embedded. Thus an embedded closed profile curve  has at most one vertical
tangent in $x>0$. Applying the same result to the reflected profile curve
gives the corresponding statement in $x<0$. This holds for every $n\ge2$.

\begin{remark}\label{re:notation}
When we need to distinguish the component functions of $X$ from the
independent variables $x$ and $r$, we write $x=f_1(s)$ and $r=f_2(s)$.
The functions $u$ and $v$ also depend on $s$, with
\[
 u(s)=f_1'(s),\qquad v(s)=f_2'(s).
\]

Using the two vertical tangents from Lemma~\ref{re:flux}, we choose
$s=0$ at the lower crossing of the $r$-axis. Let $s_{04}$ be the
length of $\gamma$. We regard $X$ as an $s_{04}$-periodic function:
\[
 X(s+s_{04})=X(s)\qquad\text{for all }s\in\mathbb R.
\]
We write
\begin{align*}
 X(0)&=(0,l), & X(s_{02})&=(0,R),\\
 X(s_{01})&=(b_1,h_1), & X_s(s_{01})&=(0,1),\\
 X(s_{03})&=(-b_2,h_2), & X_s(s_{03})&=(0,-1),\\
 X(s_{04})&=X(0).
\end{align*}
Here $0<l<R$, $b_i,h_i>0$ for $i=1,2$, and
\[
 0<s_{01}<s_{02}<s_{03}<s_{04}.
\]

Lemma~\ref{re:radial} gives a unique maximum $\rho_+$ and a unique
minimum $\rho_-$ of the distance to the origin. We choose $s_{05}$
and $s_{06}$ so that
\begin{gather*}
 \rho(s_{05})=\rho_+,\qquad \rho(s_{06})=\rho_-,\\
 s_{01}<s_{05}<s_{03}<s_{06}<s_{01}+s_{04}.
\end{gather*}
\end{remark}
\begin{lemma}\label{re:flux}
The profile curve  has precisely two vertical tangents, one on each side of
$x=0$. Between them the lower arc has $u>0$ and the upper arc has $u<0$.
Moreover,
\begin{equation}\label{re:fluxes}
 (Wu)_s=-\frac{xW}{2},\qquad
 (WH)_s=\frac{mxW}{2r},\qquad
 (WD)_s=W\left(n-\frac{\rho^2}{2}\right).
\end{equation}
\end{lemma}
\begin{proof}
Using $\alpha_s=\kappa$ from the ODE~\eqref{re:phase}, we get
$u_s=-\kappa v$ and $v_s=\kappa u$.
In addition,
\[
 \omega=\frac{mv}{r}-\frac D2,
 \qquad D_s=1-2\kappa H,\qquad H_s=\frac{\kappa D}{2}.
\]
Substitution of $\kappa=H+mu/r$ and
$D^2+4H^2=\rho^2$ proves all three identities in
\eqref{re:fluxes}. Integrating the first around the closed profile curve  gives
$\int xW\,ds=0$. Consequently $x$ has both signs: otherwise $x\equiv0$,
which is the nonclosed vertical solution. Its maximum and minimum provide
vertical tangents in $x>0$ and $x<0$, respectively. There is no vertical
tangent at $x=0$, because the regular phase initial value problem there
would agree with the invariant line $x=0$; this is incompatible with
closure. By \cite[Proposition~2(2)]{KM}, an embedded closed profile curve  has
at most one vertical tangent in $x>0$. Applying the same result to the
reflected profile curve  gives at most one in $x<0$. Since we have found one
on each side, there are exactly two vertical tangents.
At the rightmost point the counterclockwise tangent points upward,
and at the leftmost point it points downward. The claimed signs of $u$
on the two open arcs follow from the absence of other vertical points.
At both vertical points, $\kappa=H=|x|/2>0$.
\end{proof}

The next lemma shows that $\Sigma_\gamma$ has no umbilical points.
Indeed, in the notation of Remark~\ref{re:notation},
$Y(s)=f_2(s)(\kappa(s)-\kappa_o(s))$ and $f_2(s)>0$.

Alencar, Silva Neto, and Zhou \cite[Section~4]{ASNZ} studied a related
function for rotational self-shrinking surfaces in $\mathbb R^3$,
whose zeros correspond to umbilical points. The second-order equation
for $Y$ used below is related to the equation for the second fundamental
form obtained by Colding and Minicozzi \cite[Lemma~10.8]{CM}.

\begin{lemma}\label{re:gap}
On the whole profile curve  one has $Y=r\kappa+u>0$.
\end{lemma}
\begin{proof}
We use the notation of Remark~\ref{re:notation}, with all functions
depending on the arclength parameter $s$.
On the upper arc, $s\in(s_{01},s_{03})$, the function $f_1(s)$ decreases
from $b_1$ to $-b_2$ and crosses zero exactly once. The second identity
in \eqref{re:fluxes} shows that $W(s)H(s)$ first increases and then
decreases. Since $W(s)>0$ and
\[
 H(s_{01})=\frac{b_1}{2}>0,\qquad H(s_{03})=\frac{b_2}{2}>0,
\]
we have $H(s)>0$ throughout this upper arc.

Let $\mu(s)=W(s)/f_2(s)^2$. For a function $F=F(s)$, define
\[
 (\mathcal A F)(s)
 =\frac{\bigl(\mu(s)F_s(s)\bigr)_s}{\mu(s)}
  +\left(\kappa(s)^2-\frac{3m v(s)^2}{f_2(s)^2}\right)F(s).
\]
Direct differentiation of \eqref{re:phase} gives
\begin{gather*}
 \kappa_s(s)=-\omega(s)\kappa(s)-\frac{m u(s)v(s)}{f_2(s)^2},
 \qquad Y_s(s)=f_2(s)\kappa_s(s),\\
 \mathcal A Y=0,\qquad
 (\mathcal A u)(s)=\frac{2H(s)v(s)^2}{f_2(s)}.
\end{gather*}

At the two vertical tangents,
\[
 Y(s_{01})=\frac{b_1h_1}{2}>0,\qquad
 Y(s_{03})=\frac{b_2h_2}{2}>0.
\]
If $Y(s_*)=Y_s(s_*)=0$, uniqueness for the linear ODE
$\mathcal A Y=0$ would give $Y\equiv0$, contradicting these values.
Thus every zero of $Y$ has nonzero derivative and changes sign.

Suppose that $Y$ is not positive on $(s_{01},s_{03})$.
Then there are $s_1,s_2$ with $s_{01}<s_1<s_2<s_{03}$ such that
\[
 Y(s_1)=Y(s_2)=0,\qquad Y(s)<0\quad\text{for }s\in J=(s_1,s_2).
\]
Take $\psi(s)=-u(s)>0$ on this interval. Since $H(s)>0$, we have
$(\mathcal A\psi)(s)\le0$.
Writing $z(s)=Y(s)/\psi(s)$, the equation $\mathcal A Y=0$ becomes
\[
 (\mu\psi^2 z_s)_s=-\mu\psi(\mathcal A\psi)z.
\]
Since $z(s_1)=z(s_2)=0$, multiplication by $z$ and integration gives
\[
 -\int_J\mu\psi^2 z_s^2\,ds
   =-\int_J\mu\psi(\mathcal A\psi)z^2\,ds\ge0.
\]
The left side is strictly negative because $\mu>0$, $\psi>0$, and
$z$ is negative in $J$ and zero at its endpoints. This is impossible.
Therefore $Y(s)>0$ on the upper arc.

On the lower arc, $s\in(s_{03},s_{01}+s_{04})$, we have $u(s)>0$.
By periodicity, $Y(s_{01}+s_{04})=Y(s_{01})>0$.
If $Y$ is not positive on this arc, there are $s_1,s_2$ with
$s_{03}<s_1<s_2<s_{01}+s_{04}$ such that
$Y(s_1)=Y(s_2)=0$ and $Y(s)<0$ for $s\in J=(s_1,s_2)$.
Take $\psi(s)=u(s)>0$. On this interval,
\[
 H(s)=\frac{Y(s)-n u(s)}{f_2(s)}<0,
\]
so $(\mathcal A\psi)(s)\le0$. The same argument with
$z(s)=Y(s)/\psi(s)$ gives the same contradiction.
Thus $Y(s)>0$ on the lower arc as well. Together with the endpoint
values and periodicity, this proves $Y(s)>0$ for all $s$.
\end{proof}

\begin{lemma}\label{re:radial}
The function $\rho$ has exactly one minimum $\rho_-$ and one maximum
$\rho_+$, both nondegenerate, and
$0<\rho_-<\sqrt{2n}<\rho_+$. In the variables
\[
 y=\log\rho,\qquad \varphi=\arctan(x/r),\qquad
 a=\log\rho_-,\quad b=\log\rho_+,
\]
the profile curve  consists of two branches
$\varphi_L(y)<\varphi_R(y)$ on $(a,b)$. They satisfy
\begin{equation}\label{re:radialode}
 \varphi_{yy}=(1+\varphi_y^2)
        \left(\mathcal B(y)\varphi_y-m\tan\varphi\right),
 \qquad \mathcal B(y)=\frac{e^{2y}}2-n.
\end{equation}
Put $f=\varphi_R$ and $h=-\varphi_L$. The width $d=f+h$ is positive
in $(a,b)$, vanishes at both endpoints, and has exactly one critical
point, which is a strict maximum. For both $g=f,h$,
\[
 g_y\longrightarrow+\infty\quad(y\downarrow a),\qquad
 g_y\longrightarrow-\infty\quad(y\uparrow b).
\]
Furthermore, with
\begin{equation}\label{re:energy}
 E_g=\tfrac12\log(1+g_y^2)-m\log\cos g,
\end{equation}
one has $E_f-E_h\to0$ at both endpoints.
\end{lemma}
\begin{proof}
We use the notation of Remark~\ref{re:notation} and set
\[
 \eta(s)=f_1(s)^2+f_2(s)^2=\rho(s)^2.
\]
Using the ODE~\eqref{re:phase}, we obtain
\[
 \eta_s(s)=2D(s),\qquad
 u(s)\eta_{ss}(s)-u_s(s)\eta_s(s)=2Y(s)>0.
\]
The curve $(f_1(s),\eta(s))$ is simple and closed, since $f_2(s)>0$
and we can recover $f_2(s)$ as $\sqrt{\eta(s)-f_1(s)^2}$.
Its tangent never vanishes: if $u=0$, then $D=f_2v\ne0$.
Its signed curvature is
\[
 \frac{u\eta_{ss}-u_s\eta_s}{(u^2+\eta_s^2)^{3/2}}
 =\frac{2Y}{(u^2+4D^2)^{3/2}}>0.
\]
Thus this curve is strictly convex, so $\eta(s)$ has exactly one
minimum and one maximum. At either point, $\eta_s=2D=0$, and
\[
 u\eta_{ss}=2Y>0.
\]
Hence both second derivatives are nonzero, with $u>0$ at the minimum
and $u<0$ at the maximum. Since $\rho=\sqrt{\eta}>0$, the same points
are the unique minimum and maximum of $\rho$, also with nonzero
second derivatives. We denote their parameters by $s_{06}$ and
$s_{05}$, respectively, as in Remark~\ref{re:notation}.
At a zero of $D$, the last identity in \eqref{re:fluxes} gives
\[
 D_s=n-\frac{\rho^2}{2}.
\]
Its sign at the minimum and maximum proves
$0<\rho_-<\sqrt{2n}<\rho_+$.

Since $\rho_s=D/\rho$ and the only critical points are the minimum
and maximum just found,
\[
 \rho_s(s)<0\quad(s_{05}<s<s_{06}),\qquad
 \rho_s(s)>0\quad(s_{06}<s<s_{05}+s_{04}).
\]
Let $g_1(\rho)$ and $g_2(\rho)$ be the inverses on these two intervals,
respectively. They are defined for $\rho_-<\rho<\rho_+$ and satisfy
\begin{gather*}
 \rho(g_1(\rho))=\rho(g_2(\rho))=\rho,\\
 s_{05}<g_1(\rho)<s_{06}<g_2(\rho)<s_{05}+s_{04}.
\end{gather*}
These two intervals cover one period apart from the two extrema,
so the inverses describe the two open arcs of the profile curve .
Both inverses tend to $s_{06}$ as $\rho\downarrow\rho_-$.
Since $f_1'(s_{06})=u(s_{06})>0$, we have
\[
 f_1(g_1(\rho))<f_1(g_2(\rho))
\]
for $\rho$ sufficiently close to $\rho_-$.
This inequality holds throughout $(\rho_-,\rho_+)$.
Indeed, equality at some $\rho$ would also give
$f_2(g_1(\rho))=f_2(g_2(\rho))$, because the two points have the same
distance from the origin and $f_2>0$. This would give the same profile curve
point at two distinct parameters within one period, contradicting
that the profile curve  is simple.

Now write
\[
 y(s)=\log\rho(s),\qquad
 \varphi(s)=\arctan\frac{f_1(s)}{f_2(s)},
\]
and define, for $a<y<b$,
\[
 \varphi_L(y)=\varphi(g_1(e^y)),\qquad
 \varphi_R(y)=\varphi(g_2(e^y)).
\]
The two points have the same $\rho=e^y$, so
\[
 \sin\varphi_L(y)=\frac{f_1(g_1(e^y))}{e^y}
 <\frac{f_1(g_2(e^y))}{e^y}=\sin\varphi_R(y).
\]
Both angles lie in $(-\pi/2,\pi/2)$, where sine is strictly increasing.
Therefore $\varphi_L(y)<\varphi_R(y)$.
As $\rho\uparrow\rho_+$, the inverses tend to $s_{05}$ and
$s_{05}+s_{04}$, respectively. Together with their common limit at
$\rho_-$ and the periodicity of $X$, this shows that the angle branches
meet at both endpoints. Thus $d=\varphi_R-\varphi_L=f+h$ is positive
inside $(a,b)$ and tends to zero at both endpoints.
Also, $D<0$ on the branch defined by $g_1$ and $D>0$ on the branch
defined by $g_2$.
Differentiation with respect to $s$ gives
\[
 y_s=\frac{D}{\rho^2},\qquad
 \varphi_s=-\frac{2H}{\rho^2},\qquad
 y_s^2+\varphi_s^2=\frac1{\rho^2}.
\]
On either open branch $D\ne0$, so
\[
 \varphi_y=\frac{\varphi_s}{y_s}=-\frac{2H}{D},\qquad
 \frac{d}{dy}=\frac{\rho^2}{D}\frac{d}{ds}.
\]
Differentiating $\varphi_y$ and substituting the ODE~\eqref{re:phase}
gives \eqref{re:radialode}.
At either distance extremum, $D=0$, and the definitions give
\[
 4H^2=\rho^2,\qquad f_2=-2Hu.
\]
Since $u>0$ at the minimum and $u<0$ at the maximum, we have
$2H=-\rho$ at the minimum and $2H=\rho$ at the maximum.
Combining these values with the signs of $D$ gives the stated slope
limits for $f=\varphi_R$ and $h=-\varphi_L$.

Both $f$ and $h$ satisfy \eqref{re:radialode}. At a critical point
of $d=f+h$, write $p=f_y=-h_y$. Then
\[
 d_{yy}=-m(1+p^2)(\tan f+\tan h)
       =-m(1+p^2)\frac{\sin(f+h)}{\cos f\cos h}<0,
\]
because $0<f+h<\pi$ and both cosines are positive.
The positive function $d$, with zero endpoint values, has an interior
maximum. Every critical point is a strict maximum, and two such
maxima would require a minimum between them. Thus there is exactly
one critical point.

It remains to prove that $E_f-E_h$ tends to zero at each endpoint.
For a fixed $y\in(a,b)$, put
\[
 s_L=g_1(e^y),\qquad s_R=g_2(e^y).
\]
From the preceding formulas,
\[
 1+\varphi_y^2=\frac{\rho^2}{D^2},\qquad
 \cos\varphi=\frac{f_2}{\rho}.
\]
Changing $\varphi_L$ to $-\varphi_L$ changes neither its cosine nor
its squared derivative. Therefore \eqref{re:energy} gives
\[
 E_f(y)-E_h(y)
 =\log\frac{|D(s_L)|}{|D(s_R)|}
  -m\log\frac{f_2(s_R)}{f_2(s_L)}.
\]
Let $s_*$ be either $s_{05}$ or $s_{06}$ and put
$\rho_*=\rho(s_*)$. At the minimum, both $s_L$ and $s_R$ tend to
$s_{06}$. At the maximum, $s_L\to s_{05}$ and
$s_R\to s_{05}+s_{04}$; by periodicity we may evaluate the right-hand
quantities at $s_R-s_{04}$. Thus in either case both arclength values
can be taken near $s_*$.
Since $D(s_*)=0$, $D_s(s_*)\ne0$, and $(\rho^2)_s=2D$, we get
\[
 \lim_{s\to s_*}\frac{D(s)^2}{\rho(s)^2-\rho_*^2}
 =\lim_{s\to s_*}\frac{2D(s)D_s(s)}{2D(s)}
 =D_s(s_*)\ne0.
\]
The left and right points have the same value of $\rho$. Hence
$D(s_L)^2/D(s_R)^2\to1$. Also,
$f_2(s_R)/f_2(s_L)\to1$, since both tend to $f_2(s_*)>0$.
The formula above now gives $E_f-E_h\to0$ at both endpoints.
\end{proof}

\begin{lemma}\label{re:zeros}
If the profile curve  is not invariant under $(x,r)\mapsto(-x,r)$, the function
$w=f-h$ has finitely many zeros in $(a,b)$, all simple, and assumes both
positive and negative values.
\end{lemma}
\begin{proof}
Write $p=f_y$, $q=h_y$, $\psi=\arctan p-\arctan q$, and
\[
 k=\frac{p-q}{\arctan p-\arctan q}>0,
\]
using $k=1+p^2$ when $p=q$. This extension is smooth and positive,
as follows from
\[
 k^{-1}=\int_0^1\frac{d\theta}{1+(q+\theta(p-q))^2}>0.
\]
Equation~\eqref{re:radialode} gives
\[
 w_y=k\psi,\qquad
 \psi_y=\mathcal B k\psi-m(\tan f-\tan h).
\]
Define
\[
 I(y)=\exp\left(-\int_{\log\sqrt{2n}}^y \mathcal B(t)k(t)\,dt\right).
\]
The base point is in $(a,b)$ and $\mathcal B$ is negative on its left and positive
on its right, so $0<I\leq1$. Moreover,
\[
 (I\psi)_y=-mI(\tan f-\tan h).
\]
At either endpoint both derivative angles have the same limit, and
therefore $I\psi\to0$. The functions $f,h$ remain in a compact subset
of $(-\pi/2,\pi/2)$: the original profile curve  is compact in $r>0$.
Thus the right side is bounded and integrable, and endpoint integration
gives
\[
 \int_a^b I(\tan f-\tan h)\,dy=0.
\]
Since tangent is strictly increasing, $w$ must take both signs unless
$w\equiv0$. A multiple interior zero of $w$ would give identical initial
data for the regular second-order equation, hence $f=h$ everywhere.
If $w(a)=0$ or $w(b)=0$, where endpoint values denote continuous
limits, the corresponding distance extremum would satisfy $x=0$ and
$D=rv=0$, hence have horizontal tangent. After shifting the arclength
parameter so that this point is $s=0$, the curve
$\widetilde X(s)=(-x(-s),r(-s))$ is a solution with the same position
and horizontal tangent at zero. Reflection, together with reversal of
the arclength parameter, therefore preserves the full phase initial
data, modulo $2\pi$ in the angle. Uniqueness for
\eqref{re:phase} implies reflection of the whole profile curve . In the
nonsymmetric case the endpoint values are therefore nonzero, so zeros
cannot accumulate there. An interior accumulation at $y_*$ would give
$w(y_*)=w_y(y_*)=0$ by Rolle's theorem. Thus
\[
 f(y_*)=h(y_*),\qquad f_y(y_*)=h_y(y_*).
\]
Since both $f$ and $h$ satisfy \eqref{re:radialode}, uniqueness gives
$f=h$ throughout $(a,b)$. By continuity, $f(a)=h(a)$, so $w(a)=0$.
As shown above, this implies that the profile curve  is invariant under
$(x,r)\mapsto(-x,r)$, contradicting the hypothesis.
Therefore the zeros of $w$ have no accumulation point in $[a,b]$.
Since $[a,b]$ is compact, there are only finitely many zeros.
\end{proof}


A zero of $w$ in $(a,b)$ means that the two profile curve  points at distance $\rho$
from the origin are reflections of each other across $x=0$.
Reflection across $x=0$ gives another solution of \eqref{re:phase}.
Indeed, direct substitution shows that
$\widetilde X(s)=(-x(-s),r(-s))$, with tangent angle $-\alpha(-s)$,
satisfies the same ODE and has the same counterclockwise orientation.
Its left and right angle branches are $-\varphi_R$ and $-\varphi_L$,
respectively, so reflection interchanges $f$ and $h$. It preserves
$d=f+h$ and all the radii where $w=0$.
For a nonsymmetric profile curve , Lemma~\ref{re:zeros} gives finitely many
zeros of $w$. Thus, in the proof of the next lemma, we may reflect the
profile curve  if necessary and assume $f>h$ for $\rho$ sufficiently close
to $\rho_+$.

\begin{lemma}\label{re:lastzero}
Suppose the profile curve  is not invariant under reflection across $x=0$.
Let $\rho_*$ be the largest common distance from the origin of two
distinct points $(x,r)$ and $(-x,r)$ on the profile curve .
Then $\rho_*<\sqrt{2n}$.
\end{lemma}
\begin{proof}
Let $t=\log\rho_*$, the last zero of $w=f-h$.
By the preceding observation, we may assume $w>0$ on $(t,b)$.
We use $y=\log\rho$, so $\mathcal B=\rho^2/2-n$ and
$\mathcal B_y=\rho^2>0$. Put
\[
 p=f_y,\qquad q=h_y,\qquad \psi=\arctan p-\arctan q.
\]
The identity in Lemma~\ref{re:zeros} gives
\[
 I(y)\psi(y)
 =m\int_y^b I(\tau)(\tan f(\tau)-\tan h(\tau))\,d\tau>0
 \qquad(t\leq y<b).
\]
Thus $p>q$ throughout $[t,b)$.

For $a<y<b$, define
\[
 \Omega=\rho^n e^{-\rho^2/4},\qquad
 \Gamma=\Omega^{-1/n},\qquad
 U(\xi)=\frac{\xi}{\sqrt{1+\xi^2}}.
\]
Then $\Omega_y=-\mathcal B\Omega$ and
$\Gamma_y=(\mathcal B/n)\Gamma$. Both $\Omega$ and $\Gamma$ have
finite positive limits at $a,b$, and $U$ is strictly increasing.
For $g=f,h$, put
\[
 P_g=\Omega\cos^n g\,U(g_y),\qquad
 Q_g=\frac{\Omega\cos^m g\sin g}{\sqrt{1+g_y^2}},\qquad
 T_g=nQ_g-\mathcal B P_g.
\]
Direct differentiation using \eqref{re:radialode} gives
\begin{align*}
 (P_g)_y&=-(m+ng_y^2)Q_g,\\
 (T_g)_y&=(n-\rho^2)P_g-\mathcal B Q_g.
\end{align*}
Set
\[
 M=P_f-P_h,\qquad Z=T_f-T_h.
\]
Since $Q_f-Q_h=(Z+\mathcal B M)/n$, these derivative formulas give
\begin{equation}\label{re:moment}
 Z_y+\frac{\mathcal B}{n}Z=-\frac{\rho^4}{4n}M,
\end{equation}
where we used
$n-\rho^2-\mathcal B^2/n=-\rho^4/(4n)$.
We will also use the identity
\begin{equation}\label{re:Mdecomposition}
 \frac M\Omega
 =\cos^n f\bigl(U(p)-U(q)\bigr)
  +(\cos^n f-\cos^n h)U(q).
\end{equation}

For $g=f,h$, the slope limits in Lemma~\ref{re:radial} give
\[
 Q_g\longrightarrow0,\qquad
 P_g\longrightarrow
 \begin{cases}
  \Omega(a)\cos^n g(a),&y\downarrow a,\\
  -\Omega(b)\cos^n g(b),&y\uparrow b.
 \end{cases}
\]
Since $f=-h$ at both endpoints, $M$ and $Z$ have zero limits there.
Also, $P_g,Q_g$ are bounded, so the integrals of \eqref{re:moment}
used below converge absolutely.
Integrating \eqref{re:moment} toward $b$, using $Z\to0$, gives
\begin{equation}\label{re:momentint}
 Z(y)=\Gamma(y)^{-1}\int_y^b
       \frac{\Gamma(\tau)\rho(\tau)^4}{4n}M(\tau)\,d\tau.
\end{equation}

At $t$ we have $f=h=d/2>0$, so $p>q$ implies $M(t)>0$.
On $(t,b)$,
\[
 f^2-h^2=wd>0,\qquad \cos^n f<\cos^n h.
\]
Consequently \eqref{re:Mdecomposition} gives $M>0$ whenever
$q\leq0$: its first term is positive and its second term is
nonnegative. In particular, $M>0$ near $b$.

If $M$ has a zero in $(t,b)$, its zero set is a compact subset of
that interval. Let $y_0$ be its last zero. Then $M>0$ on $(y_0,b)$,
so $M_y(y_0)\geq0$, and \eqref{re:momentint} gives $Z(y_0)>0$.
The preceding sign argument forces $p>q>0$ at $y_0$. Put
$C=P_f(y_0)=P_h(y_0)>0$. At this point,
$Z=n(Q_f-Q_h)$, and the derivative formula for $P_g$ gives
\[
 M_y+\frac mn Z=-nC(p\tan f-q\tan h)<0.
\]
Indeed, $f=(w+d)/2>0$, and
\[
 p\tan f-q\tan h
 =(p-q)\tan f+q(\tan f-\tan h)>0.
\]
The left side is positive because $M_y(y_0)\geq0$ and $Z(y_0)>0$,
a contradiction. Hence $M>0$ throughout $[t,b)$, and
\eqref{re:momentint} gives $Z(t)>0$.

Suppose $\mathcal B(t)\geq0$, and put $\theta=f(t)=h(t)=d(t)/2>0$.
At $t$,
\[
 Z(t)=n\Omega\cos^m\theta\sin\theta
 \left(\frac1{\sqrt{1+p^2}}-\frac1{\sqrt{1+q^2}}\right)
 -\mathcal B(t)M(t).
\]
If $p+q\geq0$, then $p^2-q^2=(p-q)(p+q)\geq0$, making the
right side nonpositive. This contradicts $Z(t)>0$. Thus
$d_y(t)=p+q<0$. Since $d$ has exactly one critical point, a strict
maximum, $d_y=p+q<0$ throughout $[t,b)$. Also
$\mathcal B>0$ on $(t,b)$. Direct differentiation of
\eqref{re:energy} therefore gives
\[
 (E_f-E_h)_y=\mathcal B(p-q)d_y<0\qquad(t<y<b).
\]
At $t$ the equality $f=h$, together with $p>q$ and $p+q<0$, gives
$E_f(t)-E_h(t)<0$. The difference decreases from this negative
value, contradicting its zero limit at $b$. Therefore
$\mathcal B(t)<0$, which gives $\rho_*<\sqrt{2n}$.
\end{proof}

\begin{theorem}[Reflection of closed embedded profile curves]\label{re:theorem}
Every smooth simple closed positive-radius solution of
\eqref{re:phase}, in every $n\geq2$, is invariant under
$(x,r)\mapsto(-x,r)$.
\end{theorem}
\begin{proof}
Suppose otherwise. By Lemma~\ref{re:zeros}, the function $w$ has a
nonempty finite zero set. Let $t_1\leq t_2$ be its first and last
zeros. We prove that $\mathcal B(t_1)>0$ using the interval
$(a,t_1)$.

For this proof, reflect the profile curve  if necessary so that $f>h$ on
$(a,t_1)$. Reflection leaves $t_1,t_2$ and $d$ unchanged.
Use the functions $\Omega,\Gamma,U,P_g,Q_g,T_g$ defined in the proof
of Lemma~\ref{re:lastzero}, and put
\[
 p=f_y,\qquad q=h_y,\qquad M=P_f-P_h,\qquad Z=T_f-T_h.
\]
The identities \eqref{re:moment} and \eqref{re:Mdecomposition},
and the zero endpoint limits of $M,Z$, hold for this profile curve  as well.
Integrating the identity from Lemma~\ref{re:zeros} from $a$ gives
\[
 I(y)(\arctan p-\arctan q)
 =-m\int_a^y I(\tau)(\tan f(\tau)-\tan h(\tau))\,d\tau<0
 \qquad(a<y\leq t_1).
\]
Thus $p<q$ throughout $(a,t_1]$.
This time, integrating \eqref{re:moment} from $a$, where $Z\to0$,
gives
\begin{equation}\label{re:firstmomentint}
 Z(y)=-\Gamma(y)^{-1}\int_a^y
       \frac{\Gamma(\tau)\rho(\tau)^4}{4n}M(\tau)\,d\tau.
\end{equation}

At $t_1$, $f=h=d/2>0$, so $p<q$ gives $M(t_1)<0$.
On $(a,t_1)$, $f^2-h^2=wd>0$, and hence
$\cos^n f<\cos^n h$. Formula~\eqref{re:Mdecomposition} shows
$M<0$ whenever $q\geq0$: its first term is negative and its
second term is nonpositive. In particular, $M<0$ near $a$.

Since $M<0$ near $a$ and at $t_1$, its zero set in $(a,t_1)$,
if nonempty, is compact. Let $y_0$ be its first element.
Then $M<0$ on $(a,y_0)$, so $M_y(y_0)\geq0$, while
\eqref{re:firstmomentint} gives $Z(y_0)>0$. The preceding sign
argument forces $p<q<0$ at $y_0$. Now
$C=P_f(y_0)=P_h(y_0)<0$, and the same derivative calculation gives
\[
 M_y+\frac mn Z=-nC(p\tan f-q\tan h)<0.
\]
Here $f=(w+d)/2>0$ and
\[
 p\tan f-q\tan h
 =(p-q)\tan f+q(\tan f-\tan h)<0.
\]
The left side is again positive because $M_y(y_0)\geq0$ and
$Z(y_0)>0$, a contradiction. Thus $M<0$ throughout $(a,t_1]$, and
\eqref{re:firstmomentint} gives $Z(t_1)>0$.

Suppose $\mathcal B(t_1)\leq0$, and put
$\theta=f(t_1)=h(t_1)=d(t_1)/2>0$. At $t_1$,
\[
 Z(t_1)=n\Omega\cos^m\theta\sin\theta
 \left(\frac1{\sqrt{1+p^2}}-\frac1{\sqrt{1+q^2}}\right)
 -\mathcal B(t_1)M(t_1).
\]
If $p+q\leq0$, then $p^2-q^2=(p-q)(p+q)\geq0$.
Both terms on the right are then nonpositive, contrary to
$Z(t_1)>0$. Therefore $d_y(t_1)=p+q>0$.
Since $d$ has exactly one critical point, a strict maximum,
we have $p+q>0$ throughout $(a,t_1]$.
Also $\mathcal B<0$ on $(a,t_1)$, so
\[
 (E_f-E_h)_y=\mathcal B(p-q)d_y>0
 \qquad(a<y<t_1).
\]
At $t_1$, $f=h$, $p<q$, and $p+q>0$ imply
$E_f(t_1)-E_h(t_1)<0$. At every earlier interior point the
difference satisfies
\[
 E_f(y)-E_h(y)<E_f(t_1)-E_h(t_1)<0\qquad(a<y<t_1),
\]
contradicting its zero limit at $a$. Thus $\mathcal B(t_1)>0$.

By Lemma~\ref{re:lastzero}, $e^{t_2}<\sqrt{2n}$, whereas
$\mathcal B(t_1)>0$ means $e^{t_1}>\sqrt{2n}$.
The smallest and largest radii of these reflected pairs would
therefore satisfy
\[
 \sqrt{2n}<e^{t_1}\leq e^{t_2}<\sqrt{2n}.
\]
This contradiction proves that the profile curve  is invariant under
$(x,r)\mapsto(-x,r)$.
\end{proof}

\section{Geometry of a reflected closed profile curve }\label{sy:geometry}
The preceding reflection argument reduces the classification to profile curves invariant under
$(x,r)\mapsto(-x,r)$.  Throughout this section the
profile curve  is oriented counterclockwise. The two intersections with the $r$-axis
have horizontal tangents: reflection preserves the tangent line there. We keep the parameters from Remark~\ref{re:notation} and write
\[
 X(0)=(0,l),\qquad X(s_{01})=(b,h),\qquad X(s_{02})=(0,R),\qquad l<R,
\]
for the lower crossing, the rightmost point, and the upper crossing. Thus
$u=\cos\alpha>0$ on $(0,s_{01})$ and $u<0$ on $(s_{01},s_{02})$; at the three
marked points the tangent angles are $0,\pi/2,\pi$.

We use the positivity of $Y=r\kappa+u$ proved in the previous section.
For the calculations below, we keep
\[
 D=xu+rv,\quad W=r^m e^{-(x^2+r^2)/4},\quad
 \omega=\frac{W_s}{W},\quad\kappa_o=-\frac ur.
\]
Of the identities proved in Section~\ref{sec:reflection}, we will use
\begin{equation}\label{sy:fluxes}
\begin{aligned}
 (WD)_s&=\tfrac12W(2n-x^2-r^2),& (Wu)_s&=-\frac{xW}{2},\\
 \kappa_s&=-\omega\kappa-\frac{muv}{r^2}.
\end{aligned}
\end{equation}
All identities here and below use Euclidean arclength.

\begin{lemma}\label{sy:radial}
The reflected profile curve  satisfies
\[
 l<\sqrt{2n}<R,\qquad D>0\quad(0<s<s_{02}).
\]
\end{lemma}
\begin{proof}
By Lemma~\ref{re:radial}, the distance to the origin has exactly two
critical points, a unique minimum and a unique maximum. Reflection in
$x=0$ preserves this distance. It must therefore fix each of these
points, so both lie on the $r$-axis. They are $(0,l)$ and $(0,R)$,
and the bounds in that lemma give $l<\sqrt{2n}<R$.

There is no critical point of the distance on the open right arc.
The distance increases from $l$ to $R$, so $D=\rho\rho_s>0$ there.
\end{proof}

\begin{proposition}\label{sy:width-convexity}
Every reflected embedded closed profile curve  satisfies
\[
 v=r_s>0\quad(0<s<s_{02}),\qquad l<\sqrt{2m},\qquad b<\sqrt2,
 \qquad\kappa>0\quad\hbox{everywhere}.
\]
\end{proposition}
\begin{proof}
Define the function
\begin{equation}\label{sy:J}
 J=rW(vD_s-Dv_s)=rW(v-x\kappa).
\end{equation}
Differentiating \eqref{re:phase} and using \eqref{sy:fluxes} gives
\begin{equation}\label{sy:Jprime}
 J_s=v^2(WD)_s=\tfrac12Wv^2(2n-x^2-r^2).
\end{equation}
A direct computation using \eqref{re:phase} gives
\[
 \alpha_s(0)=\frac ml-\frac l2,\qquad
 v_s(s_{02})=-\left(\frac R2-\frac mR\right)<0.
\]
Since $v(s_{02})=0$, we have $v>0$ just before $s_{02}$.

Here $J(0)=J(s_{02})=0$. By Lemma~\ref{sy:radial},
there is a unique $s_*\in(0,s_{02})$ where $x^2+r^2=2n$.
Thus $J_s\geq0$ on $(0,s_*)$ and $J_s\leq0$ on $(s_*,s_{02})$.
If $J(\bar s)=0$ for some $0<\bar s\leq s_*$, monotonicity gives
$J=0$ on $[0,\bar s]$. Since $W>0$ and $2n-x^2-r^2>0$ on
$(0,\bar s)$, equation \eqref{sy:Jprime} gives $v=0$ there, so $r=l$
is constant. Equation \eqref{re:phase} then gives $l=\sqrt{2m}$,
and uniqueness for the same equation implies that the profile curve  is the
cylinder \eqref{re:cylinder-profile curve }, contradicting closedness.
Hence $J>0$ on $(0,s_*]$.
Since $v>0$ just before $s_{02}$, equation \eqref{sy:Jprime} gives
$J_s<0$ there. Together with $J(s_{02})=0$ and $J_s\leq0$ on
$(s_*,s_{02})$, this proves $J>0$ throughout $(0,s_{02})$.

At an interior zero of $v$, equation \eqref{sy:J} becomes
$0<J=-rWDv_s$, and hence $v_s<0$.
Since $v>0$ just before $s_{02}$, any earlier zero or negative value
would force a later upward crossing, which is impossible.
Thus $v>0$ throughout the open arc. The initial derivative
$v_s(0)=\alpha_s(0)=m/l-l/2$ is therefore nonnegative. Equality
would give the cylinder, already excluded. Hence $l<\sqrt{2m}$.

At the rightmost point $v=1$ and $\kappa=b/2$, whence
\[
 0<J(s_{01})=hW(s_{01})(1-b^2/2).
\]
This proves the width bound. It remains to prove strict convexity on
the lower arc. Its endpoint curvatures are positive:
\[
 \kappa(0)=\frac ml-\frac l2>0,\qquad \kappa(s_{01})=\frac b2>0.
\]
At any interior zero of $\kappa$, the last identity in
\eqref{sy:fluxes} and the inequalities $u,v>0$ give
\[
 \kappa_s=-\frac{muv}{r^2}<0.
\]
Thus every zero would cross from positive to negative. This is
incompatible with positive curvature at both endpoints, since a later
return to positive values would require a zero with nonnegative
derivative. Hence $\kappa>0$ on the lower arc. On the upper arc,
$Y>0$ and $u<0$ imply $\kappa>-u/r>0$. At both vertical points
$\kappa=|x|/2>0$, and reflection completes the proof.
\end{proof}

\section{Horizontal shooting and endpoint derivatives}\label{sy:shooting}

In this section we consider solutions that start horizontally at the $r$-axis. It turns out that if such a solution is part of a closed curve, then it has a well-defined first turning point $(b,h)$ with a vertical tangent line. In this section we compute the derivatives of $b$ and $h$ when they are viewed as functions of the starting point $(0,\lambda)$, and we prove useful inequalities under the additional condition that a function $G$, which depends on $\lambda$, $r$, $x$, and $\alpha$, is positive. The subsequent sections of this paper are dedicated to showing that $G>0$ for solutions that may be part of a simple closed curve.

For an initial radius $\lambda>0$, let $X(s;\lambda)$ solve
\begin{equation}\label{sy:ivp}
\begin{gathered}
 x_s=u=\cos\alpha,\qquad r_s=v=\sin\alpha,\qquad
 \alpha_s=\kappa=xv/2-Au,\\
 X(0;\lambda)=(0,\lambda),\quad\alpha(0;\lambda)=0,
\end{gathered}
\end{equation}
where
\[
 A(r)=\frac r2-\frac mr,\qquad C(r)=A_r=\frac12+\frac m{r^2},
 \qquad c=\sqrt{2m},\qquad a_0(\lambda):=\frac m\lambda-\frac\lambda2=-A(\lambda).
\]
Here $a_0(\lambda)=\kappa(0;\lambda)$ is the initial curvature, distinct from the positive function $\mathfrak a=W\kappa_o^2$ introduced below. The lower family has $0<\lambda<c$, and the upper family has
$\lambda>\sqrt{2n}$. We put $\sigma=1$ for the lower family and
$\sigma=-1$ for the upper family. The upper shooting solutions are oriented to the right and downward;
this is the reverse orientation of the upper part of a closed profile curve .
More precisely, that part is parametrized by $X(s_{02}-s)$, with angle
$\alpha(s_{02}-s)-\pi$. Thus $u$ and $v$, as well as $\kappa$ and
$\kappa_o$, change sign under this reversal. Their ratio $Q$ does not
change, and both identities in \eqref{sy:Q} hold for the new orientation.

On the part of the solution where $u=x_s>0$, put
\[
 Q=\frac{\kappa}{\kappa_o}=-\frac{r\kappa}{u},\qquad
 \mathfrak a=W\kappa_o^2>0.
\]
Direct differentiation, using \eqref{sy:ivp}, yields
\begin{equation}\label{sy:Q}
 Q_s=\frac{QD}{2}-(Q-1)(Q+m)\frac vr,
 \qquad
 (\mathfrak aQ_s)_s=2\mathfrak a(Q-1)(Q+m)\frac{v^2}{r^2}.
\end{equation}
Both formulas are used only where $u>0$. In the following sections, $B$
denotes $A(r)+a_0(\lambda)$; it is distinct from
$\mathcal B(y)$ in Section~\ref{sec:reflection}. The horizontal
initial data give $Q_s(0)=0$.

\begin{lemma}\label{sy:arrival}
Every solution in either family has a finite first vertical-tangent point reached while moving to the right,
with $b=x(g)>0$ and $h=r(g)>0$. The arclength $g$ of this point, its width $b$, and its
height $h$ are smooth functions of the initial radius.
On the open shooting arc $0<s<g$, the lower solution has $v>0$, $\kappa>0$,
and the upper solution has $v<0$, $\kappa<0$. At these points, $v(g)=1$
for the lower solution and $v(g)=-1$ for the upper solution.
\end{lemma}
\begin{proof}
For a lower initial radius, $-m<Q(0)=\lambda^2/2-m<0$ and
$v_s(0)=\kappa(0)=a_0(\lambda)>0$. Initially $0<\alpha<\pi/2$ and
$\kappa>0$. As long as these signs hold, $D=xu+rv>0$.
While $-m<Q<0$, the second equation of \eqref{sy:Q}, integrated
from zero, gives $\mathfrak aQ_s<0$. If $Q$ reaches $-m$, the
first equation gives $Q_s=-mD/2<0$ there and $Q_s<0$ whenever
$Q\leq-m$. Hence $Q_s<0$ and $Q<Q(0)<0$ persist.
There can be no first zero of $\kappa$ with $u>0$, since it would
give $Q=0$. The angle increases, so it cannot return to zero.
Thus $v,\kappa>0$ throughout the lower rightward graph.

For the upper graph,
$Q(0)=\lambda^2/2-m>1$. As long as $Q>1$,
\eqref{sy:Q} implies that $\mathfrak aQ_s$ increases strictly from zero.
The strictness follows because $v_s(0)=a_0(\lambda)<0$. Hence $Q>Q(0)>1$
and $Q_s>0$ at every point of that graph with $s>0$. Since $\kappa_o<0$,
this proves strict concavity, and therefore $v<0$.

Since $\alpha(0)=0$, \cite[Theorem~3]{KM} implies that a positive
graph defined for every $x\geq0$ must be the cylinder $r\equiv c$. Neither of our families contains the cylinder, so both
graphs have a finite right endpoint. Their limiting radii are finite
by \cite[Lemma~6]{DK}.

The lower graph has a positive limiting radius because it increases
from $\lambda>0$. For the upper graph,
\cite[Propositions~1 and~4, pp.~5 and~10--11]{DK} imply that a graph
meeting the $r$-axis with a horizontal tangent can reach $r=0$ only
if it is the round sphere profile curve . This would give $\lambda=\sqrt{2n}$,
contrary to the initial radius of the upper family.
Thus both graphs have finite endpoints $(b,h)$ with $b,h>0$.

Both coordinates are monotone before that endpoint. The Euclidean length
is therefore at most $b+|h-\lambda|$, so the endpoint is reached in finite
arclength. Since $r$ remains bounded away from zero, the right sides of \eqref{sy:ivp} are smooth there. The angle is monotone and stays between $0$ and
$\sigma\pi/2$. The values $(x,r,\alpha)$ therefore remain in a compact subset
of $r>0$, so the solution of \eqref{sy:ivp} extends to the finite
arclength endpoint. Failure of the maximal graph to continue
forces $u(g)=0$. At this endpoint $v(g)=\sigma$ and
$\kappa(g)=\sigma b/2\ne0$. In both orientations,
$u_s(g)=-\kappa(g)v(g)=-b/2<0$. Since $u>0$ on $[0,g)$ and $u_s(g)<0$, the first zero $g$ of $u$,
and hence $b$ and $h$, depend smoothly on the initial radius by the
implicit function theorem.
\end{proof}

\begin{lemma}\label{sy:jacobi}
Let $\zeta=\langle\partial_\lambda X,N\rangle$ be the normal component of $\partial_\lambda X$, with $s$ held fixed. Then
\begin{equation}\label{sy:jacobi-eq}
 \zeta_{ss}+\omega\zeta_s+
 \left(\kappa^2+\frac{mu^2}{r^2}+\frac12\right)\zeta=0,
 \qquad\zeta(0)=1,\quad\zeta_s(0)=0.
\end{equation}
At the first vertical-tangent point,
\begin{equation}\label{sy:end-derivatives}
 b'(\lambda)=-\sigma\zeta(g),\qquad
 h'(\lambda)=-\frac{2\zeta_s(g)}b.
\end{equation}
\end{lemma}
\begin{proof}
Let $T=(u,v)$ be the unit tangent. Write $\tau=\langle\partial_\lambda X,T\rangle$ and
$w=\partial_\lambda\alpha$. Differentiating these definitions and using \eqref{sy:ivp}, we obtain
\[
 \tau_s=\kappa\zeta,\qquad \zeta_s=w-\kappa\tau,
 \qquad
 w_s=-\frac{muv}{r^2}\tau-\left(\frac{v^2}{2}+Cu^2\right)\zeta-\omega w.
\]
Differentiating the middle identity and substituting the other two,
together with $\kappa_s=-\omega\kappa-muv/r^2$, gives
\eqref{sy:jacobi-eq}; here $v^2/2+Cu^2=1/2+mu^2/r^2$.
At $s=0$, we have $\partial_\lambda X=(0,1)$, so $\tau(0)=0$, $\zeta(0)=1$,
and $w(0)=0$, giving the stated initial derivative.

Differentiating $\alpha(g(\lambda);\lambda)=\sigma\pi/2$ with respect to $\lambda$ gives
$g'=-2\sigma w(g)/b$. Consequently
$b'=x_\lambda(g)$ and $h'=r_\lambda(g)-2w(g)/b$.
There $\zeta=-\sigma x_\lambda$ and
$\zeta_s=w-br_\lambda/2$, proving \eqref{sy:end-derivatives}.
All derivatives here are taken with respect to $s$ and $\lambda$, with $r>0$.
\end{proof}

Define, along either shooting family,
\begin{equation}\label{sy:comparison-quantities}
 B=A+a_0(\lambda),\quad \Theta=xv/2+a_0(\lambda)u,\quad
 \Psi=\kappa u\zeta-v\zeta_s,\quad G=Cv^2-2B\kappa u.
\end{equation}

The comparison below is related to Peng's inverse-graph criterion
\cite[Lemma~10 and Theorem~3]{Peng}. We prove the endpoint derivative
inequalities directly using the arclength parameter $s$.

\begin{lemma}\label{sy:comparison}
If $G>0$ on the open shooting arc, then
\[
 h'(\lambda)>1,\qquad \sigma b'(\lambda)>0.
\]
\end{lemma}
\begin{proof}
On the open shooting arc put
$\mu=W/v^2$, $Z=\Psi/\Theta$, and $L=(u-\zeta)/v$.
The signs of $v$ and $a_0(\lambda)$ agree. Since
$\Theta/v=x/2+a_0(\lambda)\cot\alpha>0$, the denominator $\Theta$ does not vanish.
Also $B=A(r)-A(\lambda)$ has the same sign as $v$, because $A_r=C>0$.
Substituting \eqref{sy:jacobi-eq} and \eqref{sy:ivp} into the derivatives
of \eqref{sy:comparison-quantities} yields
\begin{equation}\label{sy:comparison-flux}
 \Psi_s+\omega\Psi=\frac{v\zeta}{2},\qquad
 \Theta_s+\omega\Theta=\frac{vu-Bx}{2},\qquad
 \bigl[\mu(\Theta\Psi_s-\Psi\Theta_s)\bigr]_s
 =\mu\frac{x\Psi}{2v}G.
\end{equation}
The initial data give
\[
 \Theta(0)=\Psi(0)=a_0(\lambda),\quad\Theta_s(0)=\Psi_s(0)=0,
 \quad B=O(s^2),\quad x=O(s),\quad v\sim a_0(\lambda)s.
\]
In particular $Z\to1$ and $L\to0$ as $s\downarrow0$.
The first two formulas in \eqref{sy:comparison-flux} imply
\[
 \mu(\Theta\Psi_s-\Psi\Theta_s)
 =\frac{W}{2v^2}\{v(\Theta\zeta-\Psi u)+Bx\Psi\}\longrightarrow0,
\]
because, more precisely,
\[
 v=a_0(\lambda)s+O(s^2),\quad x=s+O(s^3),\quad
 B=O(s^2),\quad \Theta=a_0(\lambda)+O(s^2),\quad
 \Theta\zeta-\Psi u=O(s^2).
\]
Consequently the expression in braces is $O(s^3)$ and
\[
 \mu(\Theta\Psi_s-\Psi\Theta_s)=O(s)\longrightarrow0.
\]
Since $\Theta\ne0$ on the open shooting arc, this is exactly
$\mu\Theta^2Z_s\to0$ at the initial endpoint.
As long as $Z>0$, one has $\Psi/v>0$. The last equation in
\eqref{sy:comparison-flux}, integrated from zero, therefore gives
$\mu\Theta^2Z_s>0$. Starting from $Z(0)=1$, it follows that $Z>1$
and $Z_s>0$ throughout the open shooting arc: a first loss of positivity cannot
occur while $Z$ is strictly increasing.

A further differentiation gives
\begin{equation}\label{sy:L}
 L_s=\frac{\Psi-\kappa}{v^2}
 =\frac{(Z-1)\Theta+Bu}{v^2}.
\end{equation}
The numerator has the sign of $a_0(\lambda)$, strictly. Since $L(0)=0$, this proves
$\sigma L>0$. At $s=g$, $\Theta=\sigma b/2$, $\Psi=-\sigma\zeta_s$, and hence
$Z(g)=h'(\lambda)$ and $L(g)=b'(\lambda)$.
The positive increase already present on any compact interior interval
makes both endpoint inequalities strict.
\end{proof}

\begin{lemma}\label{sy:initial}
For every lower or upper initial radius,
\begin{equation}\label{sy:initial-expansion}
 G(s)=\frac{a_0(\lambda)^4(\lambda^2+2m-1)}{4\lambda^2}s^4+O(s^5).
\end{equation}
In particular $G>0$ for sufficiently small positive $s$.
\end{lemma}
\begin{proof}
The right sides of \eqref{sy:ivp} are smooth at $(0,\lambda,0)$.
We differentiate $G=Cv^2-2(A+a_0(\lambda))\kappa u$ with respect to $s$,
using \eqref{sy:ivp} and holding $a_0(\lambda)$ fixed.
At the initial values $(x,r,u,v)=(0,\lambda,1,0)$, substitution of
$a_0(\lambda)=m/\lambda-\lambda/2$ gives
\[
 G(0)=G_s(0)=G_{ss}(0)=G_{sss}(0)=0,\qquad
 G_{ssss}(0)=
 \frac{3(\lambda^2-2m)^4(\lambda^2+2m-1)}{8\lambda^6}.
\]
Taylor's formula and $a_0(\lambda)^4=(\lambda^2-2m)^4/(16\lambda^4)$ yield
\eqref{sy:initial-expansion}. Its coefficient is strictly positive since
$m\geq1$, $\lambda>0$, and $a_0(\lambda)\ne0$.
Moreover $v=a_0(\lambda)s+O(s^2)$, so
\[
 \frac{G(s)}{v(s)^2}
 =\frac{a_0(\lambda)^2(\lambda^2+2m-1)}{4\lambda^2}s^2+O(s^3)>0
\]
for sufficiently small positive $s$.
\end{proof}

\section{Lower estimates for shooting solutions of width below \texorpdfstring{$\sqrt2$}{sqrt(2)}}\label{sy:narrow}
In this section we consider horizontal shooting solutions whose width
at the first vertical-tangent point satisfies $0<b<\sqrt2$.
Every half-profile of a reflected embedded torus has this property by
Proposition~\ref{sy:width-convexity}.

At a point of a shooting arc, $x/|v|$ is the distance to the line
$x=0$ measured along the normal to the profile. It is also the radius
of the circle tangent to the profile whose center lies on that line.

\begin{lemma}\label{sy:shooting-width}
For either shooting family of width less than $\sqrt2$, the function
$x/|v|$ is strictly increasing on the open shooting arc, and
\begin{equation}\label{sy:shooting-normal}
 0<\frac{x\kappa}{v}<1,\qquad
 \frac1{|a_0(\lambda)|}<\frac{x}{|v|}<b<\sqrt2
 \qquad(0<s<g).
\end{equation}
For the lower family, put $q_0=m-l^2/2$. Then
\begin{equation}\label{sy:q0}
 q_0>\frac12\quad(m\ge1),\qquad q_0>1\quad(m\ge2).
\end{equation}
\end{lemma}
\begin{proof}
On a lower arc, $D=xu+rv>0$. On an upper arc, the proof of
Lemma~\ref{sy:arrival} gives $Q>Q(0)>1$. At an interior zero of
$D$, substitution of $x=-rv/u$ into its derivative gives
$D_s=1-Q<0$. Since $D(0)=0$ and $D_s(0)=1-Q(0)<0$, a first
return to zero is impossible, so $D<0$ on the upper arc.
Thus $x^2+r^2$ increases on the lower arc and decreases on the upper arc.

The identities \eqref{sy:J}--\eqref{sy:Jprime} follow from
\eqref{sy:ivp}, so they also hold for these shooting solutions:
\[
 J=rW(v-x\kappa),\qquad
 J_s=\frac12Wv^2(2n-x^2-r^2),\qquad J(0)=0.
\]
For a lower arc, $J_s$ is initially positive and can change sign at
most once, from positive to negative. Since
$J(g)=hW(g)(1-b^2/2)>0$, it follows that $J>0$ on the open arc.
For an upper arc, $J_s$ is initially negative and can change sign at
most once, from negative to positive. Here
$J(g)=-hW(g)(1-b^2/2)<0$, so $J<0$ on the open arc.
In both cases $J/v>0$. The signs of $\kappa$ and $v$ agree, so
\[
 0<\frac{x\kappa}{v}=1-\frac{J}{rWv}<1,\qquad
 \left(\frac{x}{|v|}\right)_s
 =\frac{u}{|v|}\left(1-\frac{x\kappa}{v}\right)>0.
\]
The initial limit of $x/|v|$ is $1/|a_0(\lambda)|$, since
$x_s(0)=1$ and $v_s(0)=a_0(\lambda)$, and its value at $s=g$ is $b$.
This proves \eqref{sy:shooting-normal}.

For a lower arc, $a_0(l)>1/\sqrt2$ and $q_0=la_0(l)>0$.
Consequently
\[
 q_0^2+q_0-m=l^2\left(a_0(l)^2-\frac12\right)>0.
\]
If $q_0\le1/2$, then $q_0^2+q_0\le3/4<m$, a contradiction.
If $m\ge2$ and $q_0\le1$, then $q_0^2+q_0\le2\le m$, again a
contradiction. This proves \eqref{sy:q0}.
\end{proof}

\begin{lemma}\label{sy:shape}
For a lower shooting solution with $q_0=m-l^2/2>1/2$, put $a_0(l)=m/l-l/2>0$.
On its open shooting arc $0<s<g$,
\begin{equation}\label{sy:shape-bounds}
\begin{gathered}
 P=x\kappa-vu^2>0,\qquad 0<x\cot\alpha<1/a_0(l),\\
 2(r-l)x\cot\alpha<x^2<2(r-l)/a_0(l).
\end{gathered}
\end{equation}
\end{lemma}
\begin{proof}
Lemma~\ref{sy:arrival} and its proof give $0<\alpha<\pi/2$ and
$Q<Q(0)=-q_0$. Consequently $q=-Q=r\kappa/u>q_0>1/2$.

Differentiation of $P$ gives
\begin{equation}\label{sy:P}
 P_s=\left(\frac{\kappa_s}{\kappa}+\frac{rvu^2}{2q}\right)P
 +\frac{v^2u^2}{rq}E,
 \qquad E=\frac{r^2}{2}(q+u^2)-m(q+1)+3q^2.
\end{equation}
These coefficients are smooth at $s=0$, and
$E(0)=q_0(2q_0-1)>0$. An integrating factor applied to \eqref{sy:P}
therefore gives $P>0$ near zero.
Suppose $P$ had a first later zero, and put $z=v^2$ at that point.
Then \eqref{sy:ivp} and $P=0$ imply
\[
 x=\frac{rvu}{q},\qquad r^2(q-z)=2q(m-q),
\]
and substitution into $E$ gives
\[
 E=\frac{(1-z/q)q^2(2q-1)+(z/q)q(m-q)}{q-z}.
\]
The relation for $r^2$ is impossible if $q\geq m$, since $m\geq1$ and
$z<1$. Thus $1/2<q<m$ and $0<z<q$, so the last expression is strictly
positive. Equation \eqref{sy:P} gives $P_s>0$ at the proposed first zero,
a contradiction.

Now $(x\cot\alpha)_s=-P/v^2<0$, with initial limit $1/a_0(l)$.
Fix $s\in(0,g)$. For $0<t<s$, we have
\[
 x(s)\cot\alpha(s)<x(t)\cot\alpha(t)<1/a_0(l).
\]
Multiplying by $2r_s(t)>0$ and integrating from $0$ to $s$, with
$r(0)=l$, gives
\[
 2(r(s)-l)x(s)\cot\alpha(s)
 <2\int_0^s x(t)\cot\alpha(t)r_s(t)\,dt
 <\frac{2(r(s)-l)}{a_0(l)}.
\]
The middle term equals $x(s)^2$, since
$(x^2)_s=2(x\cot\alpha)r_s$ and $x(0)=0$.
This proves both product inequalities in \eqref{sy:shape-bounds}.
\end{proof}

Where $v\ne0$ put $p=\cot\alpha$. From \eqref{sy:ivp},
\begin{equation}\label{sy:F}
 F:=G/v^2=C-Bxp+2ABp^2.
\end{equation}
This expression will be used separately for the upper and lower shooting solutions.

\begin{lemma}\label{sy:lower-below}
If a lower shooting solution satisfies $q_0>1/2$, then $G>0$ at every point of the open arc where
$r\leq c$.
\end{lemma}
\begin{proof}
Write $d=r-l>0$ and $M=xp$. The inequalities in \eqref{sy:shape-bounds} imply
$p^2<M/(2d)$ and $M<1/a_0(l)$.
When $r<c$, one has $A<0$ and $B>0$. Thus
\[
 F>C-BM+\frac{ABM}{d}
 >C-\frac B{a_0(l)}\left(1-\frac Ad\right)
 =\frac{d(2m-r^2)}{4a_0(l)r^2}>0.
\]
Here $1-A/d>0$, so the second inequality has the displayed direction.
At $r=c$, one has $A=0$, $C=1$, $B=a_0(l)$, and $F=1-a_0(l)M>0$.
\end{proof}

\section{The upper comparison}\label{sy:upper-section}

In this section we show that $G>0$ for the upper solutions. Therefore the desired inequalities for the derivatives of the functions $b$ and $h$ hold true.

\begin{proposition}\label{sy:upper}
For an upper shooting solution of width less than $\sqrt2$, parametrized by its initial radius
$R>\sqrt{2n}$ and oriented to the right and downward,
\[
 G>0\quad(0<s<g),\qquad b_U'(R)<0,\qquad h_U'(R)>1.
\]
Here $\sigma=-1$ in \eqref{sy:end-derivatives}, so
$b_U'(R)=\zeta(g)$ and
$h_U'(R)=-2\zeta_s(g)/b_U(R)$.
The set $I_U=\{R>\sqrt{2n}:b_U(R)<\sqrt2\}$ is either empty or a
single open interval unbounded above.
\end{proposition}
\begin{proof}
Put $k=A(R)>0$. Lemma~\ref{sy:arrival} and its proof give
$Q>Q(0)=Rk>1$. Since $v<0$, we have $0<r<R$.
Lemma~\ref{sy:shooting-width} gives $0<x\kappa/v<1$.
The equation for $\kappa$ in \eqref{sy:ivp} gives
$Q-rA=-rxv/(2u)>0$, and hence
\begin{equation}\label{sy:upper-F}
 \frac{G}{v^2}=C-\frac{r(k-A)}{Q-rA}\frac{x\kappa}{v}.
\end{equation}
Now
\[
 r(k-A)=(R-r)\left(\frac r2+\frac mR\right)>0,\qquad
 Rk-rA=\frac{(R-r)(R+r)}2>0.
\]
Since $Q>Rk$, it follows that
\begin{align*}
 \frac{G}{v^2}
 &>C-\frac{r(k-A)}{Q-rA}
 >C-\frac{r(k-A)}{Rk-rA}\\
 &=C-\frac{r+2m/R}{R+r}
 =\frac{R-r}{R+r}\left(\frac12+\frac{m(R+2r)}{Rr^2}\right)>0.
\end{align*}
Thus $G>0$ on the entire open arc.
Lemma~\ref{sy:comparison} proves the endpoint derivative inequalities.

Smooth dependence makes $I_U$ open. On each of its components $b_U$ is
strictly decreasing. If a component had a finite right endpoint, continuity
would give a limiting width no larger than the width at any fixed earlier
point of the component, and therefore strictly below $\sqrt2$.
That endpoint would itself belong to $I_U$, a contradiction.
All nonempty components are unbounded above and hence coincide.
\end{proof}

\section{A bound for the normal projection}\label{sy:projection-section}
On a lower shooting arc, $ru$ is the length of the projection of the
vertical radius segment onto the normal line. The following estimate
allows us to use the same square identity in every dimension.

\begin{lemma}\label{sy:projection}
Every lower shooting solution of width less than $\sqrt2$ satisfies
$a_0(l)ru<\sqrt m$ at every point of its open arc where $r\ge\sqrt{2m}$.
\end{lemma}
\begin{proof}
Put $a_0=a_0(l)$ and $q_0=la_0=m-l^2/2$.
Lemma~\ref{sy:shooting-width} gives $q_0>1/2$, and $q_0>1$ if $m\ge2$.
The proof of Lemma~\ref{sy:arrival} gives $q=r\kappa/u>q_0$. Since $r_s=v>0$,
\[
 (\log u)_s=-\frac{q r_s}{r}<-\frac{q_0r_s}{r}.
\]
Integrating from $u(0)=1$ and $r(0)=l$ gives
\begin{equation}\label{sy:power-bound}
 u<\left(\frac lr\right)^{q_0}.
\end{equation}

Suppose first that $m=1$, so $0<q_0=1-l^2/2<1$. We have
\[
 (ru)_s=uv(1-q).
\]
Thus $ru$ increases just after $s=0$, while $ru=0$ at $s=g$.
It attains its maximum at an interior point $s_*$. At this point
$q=1$, and the equation for $\kappa$ gives $xv=ru$.
Thus the tangent line at this point passes through the origin.
The product inequality \eqref{sy:shape-bounds}, divided by $x\cot\alpha>0$,
therefore gives
\[
 2(r-l)<x\tan\alpha=r,
\]
so $r<2l$ at $s_*$. By \eqref{sy:power-bound}, at that maximum
\[
 a_0ru<q_0(r/l)^{1-q_0}<q_0\,2^{1-q_0}<1.
\]
Indeed, $\log q_0\le q_0-1$ gives
\[
 \log\left(q_0\,2^{1-q_0}\right)
 \le-(1-q_0)(1-\log2)<0.
\]
Hence $a_0ru<1$ along the whole arc.

Suppose $m\ge2$, so $1<q_0<m$. For $r\ge c$, \eqref{sy:power-bound}
gives
\begin{equation}\label{sy:projection-power}
 \frac{(a_0ru)^2}{m}
 <\frac{q_0^2}{m}\left(\frac lr\right)^{2(q_0-1)}
 \le\frac{q_0^2}{m}\left(1-\frac{q_0}{m}\right)^{q_0-1},
\end{equation}
where $l^2/(2m)=1-q_0/m$.
Put $z=q_0^2/m>0$. The same inequality $\log t\le t-1$, applied
to $t=1-q_0/m$ and $t=z$, gives
\[
 \log\left[\frac{q_0^2}{m}
       \left(1-\frac{q_0}{m}\right)^{q_0-1}\right]
 \le\log z-z+\frac{q_0}{m}
 \le\frac{q_0}{m}-1<0.
\]
This proves $a_0ru<\sqrt m$.
\end{proof}

\section{The lower comparison}\label{sy:lower-section}
\begin{proposition}\label{sy:lower-comparison}
For every integer $m\ge1$, every lower shooting arc of width less
than $\sqrt2$ has $G>0$ throughout its open arc. Consequently
\[
 b_L'(l)>0,\qquad h_L'(l)>1.
\]
\end{proposition}
\begin{proof}
Lemma~\ref{sy:lower-below} gives $G>0$ where $r\le c$.
Suppose $r\ge c$. Lemma~\ref{sy:shooting-width} gives $x/v<b<\sqrt2$.
Since $A\ge0$, $B,u>0$, and $v^2\le1$, we have
\[
 \frac{G}{v^2}
 =C-B\frac{x}{v}u+2AB\frac{u^2}{v^2}
 >C-\sqrt2 Bu+2ABu^2.
\]
Since $\kappa=xv/2-Au>0$ and $x/v<\sqrt2$,
\[
 0\le\sqrt2 Au<\frac{xv}{\sqrt2}<v^2\le1.
\]
A direct computation gives
\begin{align*}
 C-\sqrt2 Bu+2ABu^2
 &=(Au)^2+\left(Au+\frac{\sqrt m}{r}-\frac1{\sqrt2}\right)^2\\
 &\quad+\frac{\sqrt{2m}}r
 \left(1-\frac{a_0ru}{\sqrt m}\right)(1-\sqrt2 Au)>0.
\end{align*}
The two squares are nonnegative. Both factors in the last term are
strictly positive by Lemma~\ref{sy:projection} and the preceding
inequality. This proves $G>0$. Lemma~\ref{sy:comparison} gives both endpoint
derivative inequalities.
\end{proof}

\section{Global matching of the two families}\label{sy:matching-section}
Proposition~\ref{sy:lower-comparison} gives $b_L'>0$ and $h_L'>1$
for every lower shooting parameter whose first width is less than $\sqrt2$,
in every dimension $m\geq1$.

\begin{lemma}\label{sy:lower-interval}
For every $m\geq1$, the set
$I_L=\{l\in(0,c):b_L(l)<\sqrt2\}$ is either empty or one open interval
with left endpoint zero.
\end{lemma}
\begin{proof}
It is open by smooth dependence. On each component, the lower comparison
gives $b_L'>0$. A component cannot have a positive left endpoint:
continuity there would give a width no greater than the width at any
fixed larger initial radius in the component, and hence strictly less than $\sqrt2$.
The endpoint would then belong to the open set, a contradiction.
Every nonempty component therefore has left endpoint zero, which allows
only one component.
\end{proof}

\begin{theorem}\label{sy:uniqueness}
For every integer $n\geq2$, there is exactly one smooth embedded closed
positive-radius profile curve  invariant under $(x,r)\mapsto(-x,r)$ that satisfies
\eqref{re:phase}. Its rotation is Angenent's
$S^1\times S^{n-1}$ self-shrinker.
\end{theorem}
\begin{proof}
Every candidate has $l<c$, $R>\sqrt{2n}$, and width $b<\sqrt2$,
by Lemma~\ref{sy:radial} and Proposition~\ref{sy:width-convexity}.
Its lower and upper arcs therefore supply a matching pair
\[
 b_L(l)=b_U(R),\qquad h_L(l)=h_U(R),\qquad (l,R)\in I_L\times I_U.
\]
Both parameter sets are single intervals by
Lemma~\ref{sy:lower-interval} and Proposition~\ref{sy:upper}.
If two matches had $l_1<l_2$, then $b_L(l_1)<b_L(l_2)$.
Since $b_U$ is strictly decreasing on $I_U$, their upper initial radii would
satisfy $R_1>R_2$. The strict increase of $h_U$ would give
$h_U(R_1)>h_U(R_2)$, whereas the strict increase of $h_L$ gives
$h_L(l_1)<h_L(l_2)$, contradicting the matching equalities.
Equal lower initial radii determine the same lower solution and therefore the same position and tangent at $s=g$. Reversing the orientation of the upper arc and using uniqueness for \eqref{re:phase} identifies the upper arcs as well. Reflection then identifies
the complete profile curves. Thus there is at most one candidate.
Angenent's construction \cite{Angenent}
provides such a profile curve  for every $n\geq2$, completing the proof.
\end{proof}

\begin{proof}[Proof of Theorem~\ref{main:theorem}]
By Theorem~\ref{re:theorem}, every embedded closed profile curve  is reflection
symmetric. Theorem~\ref{sy:uniqueness} therefore identifies it with
Angenent's profile curve , proving Theorem~\ref{main:theorem}.
\end{proof}

\end{document}